\documentclass[11pt,a4paper]{article}
\usepackage[T1]{fontenc}
\usepackage[utf8]{inputenc}
\usepackage{lmodern}
\usepackage{amsmath,amssymb,amsthm}
\usepackage[margin=25mm]{geometry}
\usepackage{microtype}
\usepackage{hyperref}
\hypersetup{hidelinks,pdftitle={Asymptotic Behavior of Critical Galton--Watson Branching Processes with Possibly Infinite Variance},pdfauthor={Ya. M. Khusanbaev}}
\providecommand{\tightlist}{\setlength{\itemsep}{0pt}\setlength{\parskip}{0pt}}
\allowdisplaybreaks[2]
\title{Asymptotic Behavior of Critical Galton--Watson Branching Processes with Possibly Infinite Variance}
\author{Ya. M. Khusanbaev\\[4pt]\small V. I. Romanovskiy Institute of Mathematics\\\small Academy of Sciences of the Republic of Uzbekistan\\\small\texttt{yakubjank@mail.ru}}
\date{}
\begin{document}
\maketitle
\begin{abstract}
We consider a critical Galton--Watson branching
process in which the offspring distribution may have infinite variance.
Under a regular variation assumption on the offspring probability
generating function, we establish refined asymptotic expansions for the
survival probability and the iterates of the generating function. Two
asymptotic regimes are distinguished according to the convergence or
divergence of an integral involving a slowly varying function. Uniform
asymptotic relations are established on compact subsets of \([0,1)\).
The results extend and refine several classical asymptotic relations for
critical branching processes.
\end{abstract}



\section{Introduction}\label{introduction}

Let \(\{Z(n),\,n\ge0\}\) be a Galton--Watson branching process starting with a single individual, i.e., \(\mathbb P(Z(0)=1)=1\). Let \(\xi=Z(1)\) and let its
probability generating function be

\[
f(s)=\mathbb E s^\xi=\sum_{j=0}^\infty p_js^j,\quad p_j=\mathbb P(\xi=j),\quad 0\le s\le1.
\]

We define the iterates of the generating function \(f(s)\) recursively by
\[f_0(s)=s,\qquad f_{n+1}(s)=f(f_n(s)),\quad n\ge0.\]
It is well known that the generating function of the number of individuals in the \(n\)th generation is given by
\[\mathbb E s^{Z(n)}=f_n(s).\] Write \(A=f'(1)\), \(B=f''(1)\),
\(D=f^{(3)}(1)\) and \(R=f^{(4)}(1)\), with left derivatives at 1. The
survival probability is \(Q_n=1-f_n(0)\). We exclude the deterministic
process \(f(s)=s\).

The first fundamental results on the asymptotic behavior of survival probabilities of Galton--Watson branching processes were obtained by Kolmogorov \cite{ref2}. He established that, in the subcritical case \((0<A<1,B<\infty)\), \(Q_n\sim KA^n\), where \(K\) is a positive constant, and in the critical case \((A=1,0<B<\infty,D<\infty)\), \(Q_n\sim2/(Bn)\). In the supercritical case \((A>1)\), the survival probability \(Q_n\) converges to \(1-\lambda\), where \(\lambda\) is the extinction probability.

Later, Heathcote, Seneta and Vere-Jones \cite{ref25} proved that, in the subcritical case \((0<A<1)\), the limit \(\lim_{n\to\infty} A^n/Q_n=K_0\) is finite if and only if \(\mathbb E(\xi\log^+\xi)<\infty\). Under this condition, \(Q_n\sim K_0^{-1}A^n\).

Continuous-time analogues were studied by Sevast'yanov \cite{ref12}. For a Markov branching process with infinitesimal
generating function \(F(s)=\sum_{j\ge0}P_j'(0)s^j\), we put \(a=F'(1)\),
\(b=F''(1)\), \(c=F^{(3)}(1)\). Zolotarev \cite{ref13} established the following asymptotic expansions for the survival probability \(Q(t)\).

\[
Q(t)=Ke^{at}-\frac{bK^2}{2a}e^{2at}+o(e^{2at}),\quad a<0,\ b<\infty,
\]

\[
Q(t)=\frac{2}{bt}+\frac{4c\log t}{3b^3t^2}+o\left(\frac{\log t}{t^2}\right),\quad a=0,\ b>0,\ c<\infty.
\]

In the supercritical case \(a>0\), we put \(a_\lambda=F'(\lambda)\), \(b_\lambda=F''(\lambda)\),
and \(Q_\lambda(t)=\lambda-P_0(t)\). Zolotarev \cite{ref13} obtained the following asymptotic expansion:

\[
Q_\lambda(t)=K_\lambda e^{a_\lambda t}-\frac{b_\lambda K_\lambda^2}{2a_\lambda}e^{2a_\lambda t}+o(e^{2a_\lambda t}).
\]

Here \(P_j(t)\) denotes the probability of \(j\) individuals at time
\(t\) starting from one. Related refinements and local limit results
were obtained by Chistyakov \cite{ref19}. In discrete time, Nagaev and
Mukhamedkhanova \cite{ref16} obtained expansions in powers of \(A^n\) in the
subcritical case, with the number of terms controlled by the available
factorial moments, and expansions in powers of \(f'(\lambda)^n\) in the
supercritical case. The critical case with finite third factorial moment
was also treated. In particular, for \(0<A<1\), \(B<\infty\),

\[
Q_n=KA^n+\frac{BK^2}{2A(1-A)}A^{2n}+o(A^{2n}).
\]

Seneta \cite{ref24} investigated the second-order asymptotic behavior of the survival probability of a subcritical Galton--Watson branching process. Suppose that the offspring generating function has the representation \(f(1-x)=1-Ax+x^{1+\beta}L(x)\),
\(0<\beta\le1\), where \(0<A<1\) and \(L\) is slowly varying at zero. Under these assumptions, Seneta proved that

\[
Q_n=KA^n+\frac{K^{1+\beta}}{A(1-A^\beta)}A^{(1+\beta)n}L(A^n)(1+o(1)).
\]

where \(K=\lim_{n\to\infty}Q_n/A^n>0\).

Joffe and Spitzer \cite{ref22} investigated the asymptotic behavior of subcritical and critical multitype Galton--Watson branching processes. Near-critical branching processes were studied in \cite{ref20,ref21}. See also \cite{ref14,ref15}.

For a critical process with \(0<B<\infty\), Kesten, Ney and Spitzer
\cite{ref1} proved that the following asymptotic relation holds uniformly for \(0\le s<1\):

\begin{equation}
\frac1n\left[\frac1{1-f_n(s)}-\frac1{1-s}\right]\longrightarrow\frac B2.\tag{1}\label{eq:1}
\end{equation}

Athreya and Ney \cite{ref4} referred to this result as the Basic Lemma. Setting \(s=0\) in \eqref{eq:1}, we immediately obtain

\begin{equation}
Q_n=\frac{2}{Bn}(1+o(1)).\tag{2}\label{eq:2}
\end{equation}

The Basic Lemma also readily yields the classical conditional limit theorem of Yaglom \cite{ref3}:

\begin{equation}
\mathbb P(Q_n Z(n)\le x\mid Z(n)>0)\longrightarrow1-e^{-x},\quad x\ge0.\tag{3}\label{eq:3}
\end{equation}

Under the additional assumption \(D<\infty\),
Fatou's refinement (see \cite{ref5}, Lemma 10.1) is

\begin{equation}
\frac1{1-f_n(s)}=\frac1{1-s}+\frac{Bn}2+O(\log n),\tag{4}\label{eq:4}
\end{equation}

\begin{equation}
Q_n=\frac2{Bn}\left[1+O\left(\frac{\log n}{n}\right)\right].\tag{5}\label{eq:5}
\end{equation}

Lindvall \cite{ref23} established an analogue of \eqref{eq:1} for subcritical Galton--Watson branching processes.

Slack \cite{ref6} considered the critical process with offspring generating
function

\begin{equation}
f(s)=s+(1-s)^{1+\alpha}L(1-s),\quad 0<\alpha\le1,\tag{6}\label{eq:6}
\end{equation}

where \(L\) is positive and slowly varying at zero,
i.e.~\(L(\lambda x)/L(x)\to1\) for every \(\lambda>0\). Under \eqref{eq:6},
\(\alpha nQ_n^\alpha L(Q_n)\to1\) and \(Q_nZ(n)\) conditional on
survival converges weakly to a distribution with Laplace transform
\(1-\lambda(1+\lambda^\alpha)^{-1/\alpha}\). For \(\alpha=1\) the limit
is exponential with mean one. For \(0<\alpha<1\) its distribution
function is

\[
F_\alpha(x)=1-\frac{\alpha}{\Gamma(1/\alpha)}\int_0^\infty e^{-(x/u)^\alpha}p_\alpha(u)\,\frac{du}{u},
\]

where \(p_\alpha\) is the density with Laplace transform
\(e^{-\lambda^\alpha}\). To see the formula, write
\((1+\lambda^\alpha)^{-1/\alpha}\) as the Laplace transform of the
product of a positive stable variable and an independent gamma variable
of shape \(1/\alpha\) raised to power \(1/\alpha\). This product has
density
\(\alpha\Gamma(1/\alpha)^{-1}\int e^{-(x/u)^\alpha}p_\alpha(u)du/u\),
whose Laplace transform equals the Laplace transform of the survival
function \(1-F_\alpha\). The converse question was studied by Slack
\cite{ref7}. For \(0<\alpha<1\), the offspring variance is infinite.

Bojani\'c and Seneta \cite{ref17} and de Bruijn \cite{ref18} developed tools for
asymptotic inversion. If \(L(xL^{1/\alpha}(x))/L(x)\to1\), then
\(Q_n\sim[\alpha nL(n^{-1/\alpha})]^{-1/\alpha}\). One may also use the
conjugate of \(H(x)=[\alpha L(1/x)]^{-1/\alpha}\): if \(\widetilde H\) denotes
its de Bruijn conjugate, then
\(Q_n\sim[n^{1/\alpha}\widetilde H(n^{1/\alpha})]^{-1}\). Sze \cite{ref26} studied
explicit extinction asymptotics and Markov processes associated with
critical branching processes. The boundary case \(\alpha=0\) is
different; see Nagaev and Wachtel \cite{ref9}. We restrict attention to
\(\alpha>0\).

For completeness, an iterative construction of the conjugate is as
follows. Set \(H_0(x)=1\) and \(H_{j+1}(x)=1/H(xH_j(x))\). Each \(H_j\)
is slowly varying. If for some fixed \(p\) the ratio
\(H_{p+1}(x)/H_p(x)\to1\), then \(H_p(x)H(xH_p(x))\to1\), so \(H_p\) is
asymptotically equivalent to the conjugate \(\widetilde H\) by asymptotic
inversion of \(xH(x)\). In particular,
\(Q_n\sim[n^{1/\alpha}H_p(n^{1/\alpha})]^{-1}\). A sufficient condition
of the Bojani\'c--Seneta type \cite{ref17} for the direct substitution in \eqref{eq:55}
is \(\log L(x)\log(L(cx)/L(x))\to0\) as \(x\downarrow0\) for each fixed
\(c>1\).

The exceptional case \(\alpha=0\) may lead to stretched-exponential
survival asymptotics. For example, suppose the recurrence has the exact
form \(Q_{n+1}=Q_n[1-(\log(1/Q_n))^{-\beta}]\) for all sufficiently
large \(n\), with \(\beta>1\). Writing \(y_n=\log(1/Q_n)\), one has
\(y_{n+1}-y_n=y_n^{-\beta}+O(y_n^{-2\beta})\). Taylor expansion then
gives \(y_{n+1}^{1+\beta}-y_n^{1+\beta}=1+\beta+O(y_n^{-\beta})\).
Initially this implies \(y_n\sim[(1+\beta)n]^{1/(1+\beta)}\); summing
the error yields \(y_n^{1+\beta}=(1+\beta)n+O(n^{1/(1+\beta)})\), hence
\(y_n=[(1+\beta)n]^{1/(1+\beta)}+o(1)\) and
\(Q_n\sim\exp(-[(1+\beta)n]^{1/(1+\beta)})\). This is a statement about
the recurrence, not a claim that the unmodified formula
\(s+(1-s)[-\log(1-s)]^{-\beta}\) is a generating function on the full
interval. See \cite{ref9,ref26} for results in this direction.

For constant \(L=C>0\), the analogue of \eqref{eq:1} and the representation

\begin{equation}
(1-f_n(s))^\alpha=\frac{1+\beta(n,s)}{(1-s)^{-\alpha}+\alpha Cn},\quad \sup_{s<1}|\beta(n,s)|=O(\log n/n)\tag{7}\label{eq:7}
\end{equation}

are related to the results of Li, Zhang and Zhang \cite{ref8}; a direct
proof is given in Remark 4 below. Further developments of the Basic
Lemma can be found in Imomov \cite{ref28} and Imomov and Tukhtaev \cite{ref27}.
In particular, refined asymptotic results were obtained in \cite{ref27}
under additional assumptions on the remainder in slow variation. In the
present paper we establish refined asymptotic representations under \eqref{eq:6},
without additional restrictions on the rate of slow variation. We
distinguish two regimes according to convergence or divergence of an
integral involving the slowly varying function and derive locally
uniform results for the iterates.

\section{Main results}\label{main-results}

By the representation theorem for slowly varying functions \cite{ref10}, one
can write

\begin{equation}
L(x)=C(x)\exp\left\{\int_x^1\frac{\varepsilon(t)}t\,dt\right\},\tag{8}\label{eq:8}
\end{equation}

where \(C(x)>0\), \(C(x)\to C\in(0,\infty)\) and \(\varepsilon\) is
bounded and measurable with \(\varepsilon(x)\to0\) as \(x\downarrow0\).
Introduce the following notation (the real-variable extension of \(L^*\)
is a step function):

\[
\begin{aligned}q_n(s)&=1-f_n(s),& Q_n&=q_n(0),\\ A_n(s)&=q_n(s)^\alpha,& A_n&=A_n(0),\\ B_n(s)&=A_n(s)^{-1},& B_n&=B_n(0),\\ L^*(x)&=L(Q_{\lfloor x\rfloor}),& \rho_n(s)&=\frac{L(q_n(s))}{L^*(n)}.\end{aligned}
\]

\[
M(x)=\int_1^x\frac{L^*(t)}t\,dt,\quad \gamma(x)=\int_x^\infty\frac{L^*(t)}t\,dt.
\]

\[
\begin{aligned}l(n,s)&=\sum_{k=0}^{n-1}[L(q_k(s))-L(q_n(s))],& l(n)&=l(n,0),\\ \Phi_n(s)&=\sum_{k=0}^{n-1}A_k(s)L^2(q_k(s)),\\ N(s)&=\sum_{k=0}^\infty A_k^2(s)L^3(q_k(s)).\end{aligned}
\]

\[
c_2=\frac{\alpha(1+\alpha)}2,\quad c_3=\frac{\alpha(1+\alpha)(2+\alpha)}6.
\]

For fixed \(\delta\in(0,1)\) write \(S_\delta=[0,1-\delta]\) and
\(\gamma_\delta=\log(1/\delta)\). Let

\[
\tau_n=\sup_{0<t\le Q_n}|\varepsilon(t)|,\quad \omega_n=\sup_{s\in S_\delta}\left|\frac{C(q_n(s))}{C(Q_n)}-1\right|.
\]

\subsection*{Theorem 1}\label{theorem-1}

Suppose that \eqref{eq:6} holds. (i) If the integral defining \(M(\infty)\)
diverges, then

\begin{equation}
B_n=\alpha nL^*(n)+\alpha l(n)+\frac{1+\alpha}{2}M(n)+o(M(n)).\tag{9}\label{eq:9}
\end{equation}

\begin{equation}
\begin{aligned}Q_n={}&[\alpha nL^*(n)]^{-1/\alpha}\\ &\times\left[1-\frac{\alpha l(n)+(1+\alpha)M(n)/2}{\alpha^2 nL^*(n)}+o\left(\frac{|l(n)|+M(n)}{nL^*(n)}\right)\right].\end{aligned}\tag{10}\label{eq:10}
\end{equation}

More precisely, with
\(T_n=\alpha nL^*(n)+\alpha l(n)+(1+\alpha)M(n)/2\),

\[
Q_n=T_n^{-1/\alpha}\left[1+o\left(\frac{M(n)}{nL^*(n)}\right)\right].
\]

\begin{enumerate}
\def\labelenumi{(\roman{enumi})}
\setcounter{enumi}{1}
\tightlist
\item
  If the integral converges, then
\end{enumerate}

\begin{equation}
B_n=\alpha nL^*(n)+\alpha l(n)+\Lambda-\frac{1+\alpha}{2}\gamma(n)+o(\gamma(n)).\tag{11}\label{eq:11}
\end{equation}

\begin{equation}
\begin{aligned}Q_n={}&[\alpha nL^*(n)]^{-1/\alpha}\\ &\times\left[1-\frac{\alpha l(n)+\Lambda-(1+\alpha)\gamma(n)/2}{\alpha^2nL^*(n)}+o\left(\frac{|l(n)|+1}{nL^*(n)}\right)\right].\end{aligned}\tag{12}\label{eq:12}
\end{equation}

\begin{equation}
\Lambda=1+\sum_{k=0}^\infty[B_{k+1}-B_k-\alpha L^*(k)]>1.\tag{13}\label{eq:13}
\end{equation}

The series converges. With
\(J_n=\alpha nL^*(n)+\alpha l(n)+\Lambda-(1+\alpha)\gamma(n)/2\) we also
have

\[
Q_n=J_n^{-1/\alpha}\left[1+o\left(\frac{\gamma(n)}{nL^*(n)}\right)\right].
\]

\subsection*{Remark 1}\label{remark-1}

The convergent case in Theorem 1 is possible only for \(\alpha<1\). Indeed, for \(\alpha=1\), using \eqref{eq:6}, the criticality condition \(f'(1)=1\), and Taylor's formula with integral remainder, we obtain
\[L(x)=\frac{f(1-x)-1+x}{x^2}=\int_0^1(1-t)f''(1-tx)\,dt.\]
Since \(f''\) is nondecreasing, the monotone convergence theorem implies that
\[L(x)\uparrow B/2\in(0,\infty],\qquad x\downarrow0.\]
Consequently, \(L^*(n)\) is bounded below by a positive constant, and hence \(M(\infty)=\infty\). If
\(D<\infty\), then \(L(x)=B/2-Dx/6+o(x)\), \(Q_n\sim2/(Bn)\),
\(l(n)=O(\log n)\) and \(M(n)\sim(B/2)\log n\), recovering Fatou's order
in \eqref{eq:5}.

\subsection*{Remark 2}\label{remark-2}

If \(\alpha=1\) and \(D<\infty\), put \(a=B/2\), \(b=D/6\). Then
\(L(Q_k)=a-bQ_k+o(Q_k)\) and \(\sum_{k<n}Q_k\sim a^{-1}\log n\). The
exact recurrence yields \(B_{k+1}-B_k=a+(a^2-b)Q_k+o(Q_k)\). Summation
gives

\begin{equation}
\frac1{Q_n}=\frac B2n+\left(\frac B2-\frac{D}{3B}\right)\log n+o(\log n).\tag{14}\label{eq:14}
\end{equation}

\begin{equation}
Q_n=\frac2{Bn}\left[1-\left(1-\frac{2D}{3B^2}\right)\frac{\log n}{n}+o\left(\frac{\log n}{n}\right)\right].\tag{15}\label{eq:15}
\end{equation}

The coefficient in \eqref{eq:14} can be positive, zero or negative:
\(f(s)=(1+s^2)/2\) gives \(1/2\); \(f(s)=1/(2-s)\) gives zero (indeed
\(Q_n=1/(n+1)\)); and \(f(s)=3/10+2s/3+s^{10}/30\) gives \(-7/6\).

\subsection*{Example 1}\label{example-1}

Let \(L(x)=C+O(x^{\alpha m})\), \(C>0\), \(m\ge1\). Slack's relation
gives \(L^*(n)=C+O(n^{-m})\). By summation, \(l(n)=O(\log n)\) if
\(m=1\), and \(l(n)\) converges to a finite limit if \(m>1\). In both
cases \(M(n)=C\log n+O(1)\). Theorem 1 yields

\begin{equation}
Q_n=(\alpha Cn)^{-1/\alpha}[1+O(\log n/n)].\tag{16}\label{eq:16}
\end{equation}

If \(m>1\), the more precise formula is

\begin{equation}
Q_n=(\alpha Cn)^{-1/\alpha}\left[1-\frac{1+\alpha}{2\alpha^2}\frac{\log n}{n}+o(\log n/n)\right].\tag{17}\label{eq:17}
\end{equation}

Actual offspring generating functions are \(f(s)=s+C(1-s)^{1+\alpha}\),
\(0<C\le(1+\alpha)^{-1}\), and
\(f(s)=s+C(1-s)^{1+\alpha}+K(1-s)^{1+\alpha(1+m)}\), provided \(C,K>0\),
\(\alpha(1+m)\le1\), and \(C(1+\alpha)+K(1+\alpha(1+m))\le1\). For any
\(1<r\le2\), the coefficients of \((1-s)^r\) from degree 2 onward are
nonnegative by the binomial formula. The stated conditions make the
coefficient of \(s\) nonnegative; the value and first derivative at 1
are both 1.

\subsection*{Example 2}\label{example-2}

Suppose that
\[L^*(n)=C+\frac a{\log n}+\frac d{(\log n)^2}+o((\log n)^{-2}),\]
where \(C>0,a\ne0\), and \(d\in\mathbb R\). By the definition of \(M(n)\) and direct integration, we obtain
\[M(n)=C\log n+a\log\log n+O(1).\]
We next establish the asymptotic behavior of \(l(n)\). Integration by parts and Karamata's theorem give
\[\begin{aligned}\int_{k_0}^n\frac{dt}{\log t}&=\frac n{\log n}+\int_{k_0}^n\frac{dt}{(\log t)^2}+O(1)\\&=\frac n{\log n}+\frac n{(\log n)^2}+o(n/(\log n)^2),\end{aligned}\]
where \(k_0\ge3\) is fixed. By monotonicity, the corresponding sum differs from the integral by \(O(1)\). Hence
\[\sum_{k=k_0}^{n-1}\frac1{\log k}-\frac n{\log n}\sim\frac n{(\log n)^2}.\]
Similarly,
\[\sum_{k=k_0}^{n-1}\frac1{(\log k)^2}-\frac n{(\log n)^2}=o(n/(\log n)^2).\]
By Lemma 4(i) and Karamata's theorem, the sum of the remainder terms is \(o(n(\log n)^{-2})\). Consequently, by the definition of \(l(n)\),
\[l(n)=\frac{an}{(\log n)^2}+o(n/(\log n)^2).\]
Since \(M(n)=o(|l(n)|)\) and \(L^*(n)\to C\), formula \eqref{eq:10} of Theorem 1 yields

\begin{equation}
Q_n=[\alpha nL^*(n)]^{-1/\alpha}\left[1-\frac{a}{\alpha C(\log n)^2}+o((\log n)^{-2})\right],\tag{18}\label{eq:18}
\end{equation}

or, equivalently,
\[
\begin{aligned}Q_n={}&(\alpha Cn)^{-1/\alpha}\left[1-\frac{a}{\alpha C\log n}\right.\\ &\left.+\left(\frac{(1+\alpha)a^2}{2\alpha^2C^2}-\frac{a+d}{\alpha C}\right)(\log n)^{-2}+o((\log n)^{-2})\right].\end{aligned}
\]

To show that the above asymptotic assumption can actually be realized by a critical Galton--Watson branching process, we construct the following offspring generating function. For \(0<\alpha<1\), \(a>0\), \(0<C<(1+\alpha)^{-1}\), take \(b>0\)
sufficiently small, \(b<1-\alpha\), and set

\[
f(s)=s+C(1-s)^{1+\alpha}+\frac a\alpha\int_0^b(1-s)^{1+\alpha+t}\,dt.
\]

For \(1<r<2\), the binomial coefficients \((-1)^j\binom rj\) are positive for \(j\ge2\). The coefficients of the proposed generating function are
\[p_0=C+ab/\alpha,\quad p_1=1-C(1+\alpha)-\frac a\alpha[(1+\alpha)b+b^2/2]>0\]
for sufficiently small \(b\), and
\[p_j=C(-1)^j\binom{1+\alpha}{j}+\frac a\alpha\int_0^b(-1)^j\binom{1+\alpha+t}{j}\,dt>0,\quad j\ge2.\]
Since \(f(1)=1\), monotone convergence gives normalization. Moreover,
\[f'(s)=1-C(1+\alpha)(1-s)^\alpha-\frac a\alpha\int_0^b(1+\alpha+t)(1-s)^{\alpha+t}\,dt\to1\]
as \(s\uparrow1\), and \(f''(s)\ge C\alpha(1+\alpha)(1-s)^{\alpha-1}\to\infty\). Thus the process is critical with infinite offspring variance. Here
\[L(x)=C+\frac a\alpha\frac{1-x^b}{\log(1/x)}\to C,\]
so \(L\) is slowly varying at zero. Slack's relation gives \(Q_n=(\alpha Cn)^{-1/\alpha}(1+o(1))\). With \(y_n=\log(1/Q_n)\), we have \(\alpha y_n=\log n+\log(\alpha C)+o(1)\). Hence
\[L^*(n)=C+\frac{a(1-Q_n^b)}{\log n+\log(\alpha C)+o(1)}.\]
Since \(Q_n^b=O(n^{-b/\alpha})\), expansion of the reciprocal gives
\[L^*(n)=C+\frac a{\log n}-\frac{a\log(\alpha C)}{(\log n)^2}+o((\log n)^{-2}).\]
This construction realizes the stated asymptotic assumption for positive \(a\) and \(d=-a\log(\alpha C)\); the conditional formula \eqref{eq:18} does not require \(a>0\).

\subsection*{Example 3}\label{example-3}

Let \(\log_1 x=\log x\), \(\log_{j+1}x=\log(\log_jx)\), and
\(G(x)=K_0\prod_{j=1}^m(\log_jx)^{\alpha_j}\) with \(K_0>0\),
\(\alpha_1>0\). Assume \(L^*(n)=G(n)+o(G(n)/\log n)\). Substitution
\(v=\log t\) and Karamata's theorem give
\(M(n)\sim G(n)\log n/(\alpha_1+1)\). Since
\(G'(x)/G(x)\sim\alpha_1/(x\log x)\), integration by parts and
Karamata's theorem yield

\[
\int^n G(t)\,dt=nG(n)-\frac{\alpha_1 nG(n)}{\log n}+o(nG(n)/\log n).
\]

The sum-integral discrepancy is \(O(G(n))\) by eventual monotonicity;
the summed error is \(o(nG(n)/\log n)\) by Lemma 4 and Karamata's
theorem. Thus \(l(n)\sim-\alpha_1 nG(n)/\log n\) and \(M(n)=o(|l(n)|)\).
Therefore

\begin{equation}
Q_n=[\alpha nL^*(n)]^{-1/\alpha}\left[1+\frac{\alpha_1}{\alpha\log n}+o(1/\log n)\right].\tag{19}\label{eq:19}
\end{equation}

\begin{equation}
Q_n=[\alpha nG(n)]^{-1/\alpha}\left[1+\frac{\alpha_1}{\alpha\log n}+o(1/\log n)\right].\tag{20}\label{eq:20}
\end{equation}

To show that the above asymptotic assumption can actually be realized by a critical Galton--Watson branching process, we construct the following offspring generating function. Let \(0<\alpha<1\), \(g(y)=G(e^y)\),
\(J(y)=g(\alpha y-\log\alpha-\log g(\alpha y))\), and
\(\mu_\alpha=-\pi\cot(\pi\alpha)\). Choose \(b>0\) sufficiently small so
that the arguments lie in the domain of \(J\) and \(\int_0^b w(t)dt<1\),
where

\[
w(t)=\frac{\sin(\pi\alpha)}\pi t^{\alpha-1}J(\log(1/t)+\mu_\alpha).
\]

Define the offspring generating function by
\[
f(s)=s+\int_0^b\frac{(1-s)^2}{1-s+t}w(t)\,dt.
\]

The identity \((1-s)^2/(1-s+t)=1-s-t+t^2/(1+t-s)\) yields the
coefficients

\[
\begin{aligned}p_0&=\int_0^b\frac{w(t)}{1+t}\,dt,\\p_1&=1-\int_0^b\left[1-\frac{t^2}{(1+t)^2}\right]w(t)\,dt,\\p_j&=\int_0^b\frac{t^2w(t)}{(1+t)^{j+1}}\,dt,\quad j\ge2.\end{aligned}
\]

These coefficients are nonnegative; dominated convergence gives
\(f(1)=f'(1)=1\). Substitution \(t=xu\), \(y=\log(1/x)\), gives

\[
L(x)=\frac{\sin(\pi\alpha)}\pi\int_0^{b/x}\frac{u^{\alpha-1}}{1+u}J(y+\mu_\alpha-\log u)\,du.
\]

The kernel \((\sin(\pi\alpha)/\pi)u^{\alpha-1}/(1+u)\) has mass one and
mean logarithm \(-\pi\cot(\pi\alpha)\), by differentiating the beta
integral. Thus the first-order Taylor term in \(J(y+\mu_\alpha-\log u)\)
has integral zero over the full kernel. In the variable
\(v=\mu_\alpha-\log u\) the density has exponential tails. On
\(|v|\le y/2\), \(J'/J=O(1/y)\) and \(J^{(2)}/J=O(1/y^2)\) (uniformly
for arguments in \([y/2,3y/2]\)); Taylor's remainder has integral
\(O(J(y)/y^2)\). The complementary integral and the omitted kernel tail
are exponentially small relative to \(J(y)\), since \(J\) has at most
polynomial growth and is bounded on the remaining bounded argument
interval. Hence \(L(x)=J(y)[1+O(y^{-2})]\). In particular \(L\) is
slowly varying at zero. Slack's relation now implies

\[
\log n=\alpha y_n-\log\alpha-\log g(\alpha y_n)+o(1),\quad y_n=\log(1/Q_n).
\]

Indeed \(J(y)/g(\alpha y)\to1\) because the argument shift is
\(O(\log y)\) and \(g'/g=O(1/y)\). Thus
\(J(y_n)=g(\log n+o(1))=G(n)[1+o(1/\log n)]\), and the required
assumption follows.

\subsection*{Example 4}\label{example-4}

Let \(H(x)=\prod_{j=1}^m(\log_jx)^{\beta_j}\),
\(G(x)=K_1\exp(K_2H(x))\), with \(K_1,K_2>0\), \(0<\beta_1<1\). Assume
\(L^*(n)=G(n)+o(G(n)H(n)/\log n)\). Since
\(G'/G\sim K_2\beta_1 H/(x\log x)\), l'Hôpital's rule gives

\[
M(n)\sim\frac{G(n)\log n}{K_2\beta_1H(n)}.
\]

Integration by parts yields
\(\int^n G(t)dt=nG(n)-\int^n tG'(t)dt+O(1)\). The integrand
\(tG'(t)\sim K_2\beta_1 GH/\log t\) is slowly varying, so Karamata's
theorem and Lemma 4 give \(l(n)\sim-K_2\beta_1nG(n)H(n)/\log n\). The
error from replacing the sum by the integral is \(O(G(n))\) by eventual
monotonicity. Thus \(M(n)=o(|l(n)|)\) and

\begin{equation}
Q_n=[\alpha nG(n)]^{-1/\alpha}\left[1+\frac{K_2\beta_1 H(n)}{\alpha\log n}+o(H(n)/\log n)\right].\tag{21}\label{eq:21}
\end{equation}

A more precise asymptotic representation, retaining the contribution of \(M(n)\), follows directly from Theorem 1:

\[
\begin{aligned}Q_n={}&\left[\alpha nL^*(n)+\alpha l(n)+\frac{(1+\alpha)L^*(n)\log n}{2K_2\beta_1H(n)}\right]^{-1/\alpha}\\ &\times\left[1+o\left(\frac{\log n}{nH(n)}\right)\right].\end{aligned}
\]

Note that
\[\frac{M(n)}{nL^*(n)}=o\left(\left[\frac{l(n)}{nL^*(n)}\right]^2\right).\]
Thus, the quadratic term in the Taylor expansion is asymptotically larger than the correction involving \(M(n)\). This explains why we retain the inverse-power form of the asymptotic representation. To construct an actual generating function for
\(0<\alpha<1\), use the integral kernel of Example 3, now with
\(h(y)=H(e^y)\), \(g(y)=K_1e^{K_2h(y)}\),
\(T(z)=z+\log\alpha+\log g(z)\) and \(J(y)=g(T^{-1}(\alpha y))\). The
inverse is defined for large arguments because \(T'(z)\to1\). Choose
\(b\) sufficiently small as in Example 3. Nonnegativity of the
coefficients and mean one follow from exactly the same kernel
identities.

Here \(J'(y)/J(y)=O(h(y)/y)\), \(J^{(2)}(y)/J(y)=O(h(y)^2/y^2)\), as
follows by differentiating \(T^{-1}\), using \(h'(y)=O(h(y)/y)\),
\(h^{(2)}(y)=O(h(y)/y^2)\), \(h(y)\to\infty\), and
\(T^{-1}(\alpha y)\sim\alpha y\). On \(|v|\le y/2\),
\(J(y+v)/J(y)\le e^{\eta |v|}\) for any fixed
\(\eta\in(0,\min(\alpha,1-\alpha))\) and sufficiently large \(y\), by
the bound on the logarithmic derivative. The centered kernel has an
exponential moment at this \(\eta\); Taylor's remainder therefore
contributes \(O(J(y)h(y)^2/y^2)\). Outside this region, the exponential
tails and \(\log J(y)=o(y)\) give an exponentially small relative error.
Hence \(L(x)=J(y)[1+O(h(y)^2/y^2)]\). This also proves slow variation.
Writing \(z_n=T^{-1}(\alpha y_n)\), Slack's relation gives
\(\log n=z_n+o(1)\), \(y_n\sim(\log n)/\alpha\). Since \(g'/g=O(h/y)\)
and \(h(y)/y\to0\), we obtain \(L^*(n)=G(n)[1+o(H(n)/\log n)]\), as
required.

\subsection*{Example 5}\label{example-5}

Assume \(q>0\) and \(L^*(n)=(\log n)^{-q}+o((\log n)^{-q-1})\).
Integration by parts gives
\(\int^n(\log t)^{-q}dt=n(\log n)^{-q}+qn(\log n)^{-q-1}+o(n(\log n)^{-q-1})\).
The sum-integral error is bounded, and the summed little-o term is
controlled by Lemma 4. Therefore \(l(n)\sim qn/(\log n)^{q+1}\).
Integration of \(L^*(t)/t\) gives the following three regimes.

If \(0<q<1\), \(M(n)\sim (\log n)^{1-q}/(1-q)\) and

\begin{equation}
B_n=\alpha nL^*(n)+\alpha l(n)+\frac{1+\alpha}{2(1-q)}(\log n)^{1-q}+o((\log n)^{1-q}).\tag{22}\label{eq:22}
\end{equation}

If \(q=1\), \(M(n)\sim\log\log n\) and

\begin{equation}
B_n=\alpha nL^*(n)+\alpha l(n)+\frac{1+\alpha}{2}\log\log n+o(\log\log n).\tag{23}\label{eq:23}
\end{equation}

If \(q>1\), \(\gamma(n)\sim(\log n)^{1-q}/(q-1)\) and

\begin{equation}
\begin{aligned}B_n={}&\alpha nL^*(n)+\alpha l(n)+\Lambda\\ &-\frac{1+\alpha}{2(q-1)}(\log n)^{1-q}+o((\log n)^{1-q}).\end{aligned}\tag{24}\label{eq:24}
\end{equation}

In every regime, \(B_n=\alpha n(\log n)^{-q}[1+q/\log n+o(1/\log n)]\).
Consequently,

\begin{equation}
Q_n=\frac{(\log n)^{q/\alpha}}{(\alpha n)^{1/\alpha}}\left[1-\frac{q}{\alpha\log n}+o(1/\log n)\right].\tag{25}\label{eq:25}
\end{equation}

We construct a critical offspring distribution satisfying the
assumption. For \(0<\alpha<1\), let \(\psi=\Gamma'/\Gamma\),
\(a=q/\alpha\), \(d=((1-q)\log\alpha-q\psi(q+1))/\alpha\). For
sufficiently small \(b\in(0,1-\alpha)\), put

\[
f(s)=s+\frac1{\alpha^q\Gamma(q)}\int_0^b t^{q-1}(1-s)^{1+\alpha+t}(1+at\log t+dt)\,dt.
\]

For small \(b\), the weight is positive, the binomial coefficients of
degrees at least two are nonnegative, and the integral of the weight
times \(1+\alpha+t\) is less than one. Thus the coefficient of \(s\) is
nonnegative; \(f(1)=f'(1)=1\). For \(y=\log(1/x)\) the defining integral
for \(L(x)\) can be extended to infinity with exponentially small error
(for the asymptotic calculation). The gamma integral and its derivative
give

\[
L(x)=(\alpha y)^{-q}\left[1-\frac{aq\log y}{y}+\frac{q(a\psi(q+1)+d)}{y}+o(1/y)\right].
\]

In particular \(L\) is slowly varying at zero. Slack's relation yields
\(\alpha y_n=\log n-q\log\log n+\log\alpha+o(1)\). Put \(w=\log n\).
Then \((\alpha y_n)^{-q}=w^{-q}[1+(q^2\log w-q\log\alpha)/w+o(1/w)]\).
The second factor in the preceding expression equals
\(1+[-q^2\log w+q^2\log\alpha+\alpha q(a\psi(q+1)+d)]/w+o(1/w)\). By the
chosen values of \(a,d\), both the logarithmic and constant corrections
cancel. Thus \(L^*(n)=w^{-q}+o(w^{-q-1})\), proving realizability in all
three regimes.

All the offspring generating functions constructed in Examples 2--5 correspond to critical Galton--Watson branching processes with infinite offspring variance.

\subsection*{Theorem 2}\label{theorem-2}

Suppose \eqref{eq:6} holds. Fix \(\delta\in(0,1)\). Define \(L_k(s)=L(q_k(s))\)
and

\[
\begin{aligned}d_k(s)&=B_{k+1}(s)-B_k(s)-\alpha L_k(s)-c_2A_k(s)L_k^2(s),\\ \mathcal D(s)&=\sum_{k=0}^\infty d_k(s).\end{aligned}
\]

\begin{enumerate}
\def\labelenumi{(\roman{enumi})}
\tightlist
\item
  The series defining \(N(s)\) and \(\mathcal D(s)\) converge absolutely
  and uniformly on \(S_\delta\) and define continuous functions on
  \([0,1)\). Uniformly on \(S_\delta\),
\end{enumerate}

\begin{equation}
\begin{aligned}B_n(s)={}&(1-s)^{-\alpha}+\alpha nL^*(n)\rho_n(s)+\alpha l(n,s)\\ &+c_2\Phi_n(s)+\mathcal D(s)-\frac{c_3}{\alpha^2}\frac{L^*(n)}n+o\left(\frac{L^*(n)}n\right).\end{aligned}\tag{26}\label{eq:26}
\end{equation}

\begin{equation}
\sup_{s\in S_\delta}|\rho_n(s)-1|=o(n^{-1}).\tag{27}\label{eq:27}
\end{equation}

\begin{enumerate}
\def\labelenumi{(\roman{enumi})}
\setcounter{enumi}{1}
\tightlist
\item
  If \(M(\infty)=\infty\), then uniformly on \(S_\delta\),
\end{enumerate}

\begin{equation}
l(n,s)=l(n)+o(M(n)),\tag{28}\label{eq:28}
\end{equation}

\begin{equation}
\Phi_n(s)=\alpha^{-1}M(n)+o(M(n)),\tag{29}\label{eq:29}
\end{equation}

\begin{equation}
B_n(s)=\alpha nL^*(n)+\alpha l(n)+\frac{1+\alpha}{2}M(n)+o(M(n)).\tag{30}\label{eq:30}
\end{equation}

\begin{enumerate}
\def\labelenumi{(\roman{enumi})}
\setcounter{enumi}{2}
\tightlist
\item
  If \(M(\infty)<\infty\), the series
\end{enumerate}

\[
\mathcal C(s)=\sum_{k=0}^\infty[\rho_k(s)-1]L^*(k),\quad \Phi(s)=\sum_{k=0}^\infty A_k(s)L_k^2(s)
\]

converge absolutely and uniformly on \(S_\delta\), define continuous
functions on \([0,1)\), and

\begin{equation}
l(n,s)=l(n)+\mathcal C(s)+o(\gamma(n)),\tag{31}\label{eq:31}
\end{equation}

\begin{equation}
\Phi_n(s)=\Phi(s)-\alpha^{-1}\gamma(n)+o(\gamma(n)),\tag{32}\label{eq:32}
\end{equation}

\begin{equation}
\begin{aligned}B_n(s)={}&\alpha nL^*(n)+\alpha l(n)+\Lambda\\ &-\frac{1+\alpha}{2}\gamma(n)+o(\gamma(n)),\end{aligned}\tag{33}\label{eq:33}
\end{equation}

uniformly on \(S_\delta\), with the same constant \(\Lambda\) as in
Theorem 1. In particular, for all \(s\in[0,1)\),

\begin{equation}
(1-s)^{-\alpha}+\alpha\mathcal C(s)+c_2\Phi(s)+\mathcal D(s)=\Lambda.\tag{34}\label{eq:34}
\end{equation}

\begin{enumerate}
\def\labelenumi{(\roman{enumi})}
\setcounter{enumi}{3}
\tightlist
\item
  The following decomposition holds:
\end{enumerate}

\begin{equation}
\mathcal D(s)=c_3N(s)+\mathcal R(s),\quad \mathcal R(s)=\sum_{k=0}^\infty[d_k(s)-c_3A_k^2(s)L_k^3(s)].\tag{35}\label{eq:35}
\end{equation}

The series for \(\mathcal R\) converges absolutely and uniformly on
\(S_\delta\), and \(\mathcal R\) is continuous on \([0,1)\).

\subsection*{Corollary 1}\label{corollary-1}

Under \eqref{eq:6}, define \(H_n(s)=(1-s)^{-\alpha}+\alpha nL^*(n)\) and
\(R_n(s)=B_n(s)-H_n(s)\). Then

\begin{equation}
q_n(s)=\frac{1-\varepsilon(s,n)}{H_n(s)^{1/\alpha}},\tag{36}\label{eq:36}
\end{equation}

\begin{equation}
\varepsilon(s,n)=1-\left[1+\frac{R_n(s)}{H_n(s)}\right]^{-1/\alpha}.\tag{37}\label{eq:37}
\end{equation}

\begin{equation}
\begin{aligned}R_n(s)={}&\alpha nL^*(n)[\rho_n(s)-1]+\alpha l(n,s)+c_2\Phi_n(s)\\ &+\mathcal D(s)-\frac{c_3}{\alpha^2}\frac{L^*(n)}n+o(L^*(n)/n).\end{aligned}\tag{38}\label{eq:38}
\end{equation}

\begin{equation}
\sup_{s\in S_\delta}\left|\frac{R_n(s)}{H_n(s)}\right|=O\left(\frac{|l(n)|+M(n)+1}{nL^*(n)}\right)\to0.\tag{39}\label{eq:39}
\end{equation}

\begin{equation}
\begin{aligned}\varepsilon(s,n)={}&\frac{R_n(s)}{\alpha H_n(s)}-\frac{1+\alpha}{2\alpha^2}\left(\frac{R_n(s)}{H_n(s)}\right)^2\\ &+O\left(\left|\frac{R_n(s)}{H_n(s)}\right|^3\right),\end{aligned}\tag{40}\label{eq:40}
\end{equation}

\begin{equation}
\sup_{s\in S_\delta}|\varepsilon(s,n)|=O\left(\frac{|l(n)|+M(n)+1}{nL^*(n)}\right)\to0.\tag{41}\label{eq:41}
\end{equation}

In the divergent case, uniformly on \(S_\delta\),

\begin{equation}
\begin{aligned}q_n(s)={}&[H_n(s)+\alpha l(n)+(1+\alpha)M(n)/2]^{-1/\alpha}\\ &\times[1+o(M(n)/(nL^*(n)))].\end{aligned}\tag{42}\label{eq:42}
\end{equation}

In the convergent case, uniformly on \(S_\delta\),

\begin{equation}
\begin{aligned}q_n(s)={}&[\alpha nL^*(n)+\alpha l(n)+\Lambda-(1+\alpha)\gamma(n)/2]^{-1/\alpha}\\ &\times[1+o(\gamma(n)/(nL^*(n)))].\end{aligned}\tag{43}\label{eq:43}
\end{equation}

\subsection*{Corollary 2}\label{corollary-2}

Under \eqref{eq:6}, for \(V_n(s)=[B_n(s)-(1-s)^{-\alpha}]/(nL^*(n))\), uniformly
on \(S_\delta\),

\begin{equation}
V_n(s)\to\alpha,\tag{44}\label{eq:44}
\end{equation}

\begin{equation}
Q_n^\alpha[B_n(s)-(1-s)^{-\alpha}]\to1.\tag{45}\label{eq:45}
\end{equation}

More precisely, in the divergent case,

\begin{equation}
V_n(s)=\alpha+\frac{\alpha l(n)+(1+\alpha)M(n)/2}{nL^*(n)}+o\left(\frac{M(n)}{nL^*(n)}\right),\tag{46}\label{eq:46}
\end{equation}

and in the convergent case,

\begin{equation}
\begin{aligned}V_n(s)={}&\alpha+\frac{\alpha l(n)+\Lambda-(1-s)^{-\alpha}-(1+\alpha)\gamma(n)/2}{nL^*(n)}\\ &+o\left(\frac{\gamma(n)}{nL^*(n)}\right).\end{aligned}\tag{47}\label{eq:47}
\end{equation}

\subsection*{Remark 3}\label{remark-3}

Under condition \eqref{eq:6}, the convergence in \eqref{eq:44} is uniform on the entire interval \([0,1)\) if and only if
\[L(x)\longrightarrow C\in(0,\infty),\qquad x\downarrow0.\]
The same necessary and sufficient condition applies to \eqref{eq:45}.

To prove this assertion, we put
\[h(x)=x^{-\alpha}[(1-x^\alpha L(x))^{-\alpha}-1].\]
Then \(h(x)\sim\alpha L(x)\) as \(x\downarrow0\), and the recurrence relation for \(B_n(s)\) gives
\[B_n(s)-(1-s)^{-\alpha}=\sum_{k=0}^{n-1}h(q_k(s)).\]
First, suppose that \(L(x)\to C\in(0,\infty)\) as \(x\downarrow0\). Then \(h\) is bounded on \((0,1]\) and tends to \(\alpha C\). Since \(q_k(s)\le Q_k\to0\), we have
\[\sup_{0\le s<1}|h(q_k(s))-\alpha C|\to0.\]
Consequently, by Ces\`aro summation,
\begin{equation}
\sup_{0\le s<1}\left|\frac{B_n(s)-(1-s)^{-\alpha}}n-\alpha C\right|\to0.\tag{48}\label{eq:48}
\end{equation}
Since \(L^*(n)\to C\), it follows that
\begin{equation}
\sup_{0\le s<1}|V_n(s)-\alpha|\to0.\tag{49}\label{eq:49}
\end{equation}
Conversely, suppose that \eqref{eq:49} holds, and write
\[\Delta_n=\sup_{0\le s<1}|V_n(s)-\alpha|.\]
By criticality, \(f_k'(1)=1\) for every fixed \(k\ge0\). Hence
\[\frac{q_k(s)}{1-s}\to1,\qquad s\uparrow1.\]
By the uniform convergence theorem for slowly varying functions,
\[\frac{L(q_k(s))}{L(1-s)}\to1,\qquad s\uparrow1.\]
Therefore, for each fixed \(n\ge1\),
\[\frac{B_n(s)-(1-s)^{-\alpha}}{nL(1-s)}=\frac1n\sum_{k=0}^{n-1}\frac{h(q_k(s))}{L(1-s)}\to\alpha,\qquad s\uparrow1.\]
Thus \(V_n(s)\sim\alpha L(1-s)/L^*(n)\) as \(s\uparrow1\). We put
\[\underline C=\liminf_{x\downarrow0}L(x),\qquad \overline C=\limsup_{x\downarrow0}L(x).\]
Since \(\alpha-\Delta_n\le V_n(s)\le\alpha+\Delta_n\), for all sufficiently large \(n\) we obtain
\[\left(1-\frac{\Delta_n}{\alpha}\right)L^*(n)\le\underline C\le\overline C\le\left(1+\frac{\Delta_n}{\alpha}\right)L^*(n).\]
As \(\Delta_n\to0\), these inequalities imply that \(0<\underline C\le\overline C<\infty\). Moreover, for all sufficiently large \(n\),
\[1\le\frac{\overline C}{\underline C}\le\frac{\alpha+\Delta_n}{\alpha-\Delta_n}.\]
Letting \(n\to\infty\), we obtain \(\underline C=\overline C=C\in(0,\infty)\). This proves the necessity.

Furthermore, if \(0<\underline C<\overline C<\infty\), the above inequalities yield (when \(\Delta_n<\alpha\); otherwise the bound is immediate)
\[\sup_{0\le s<1}|V_n(s)-\alpha|\ge\alpha\frac{\overline C-\underline C}{\overline C+\underline C},\qquad n\ge1.\]
Thus, even bounded oscillations of \(L(x)\) at zero prevent uniform convergence in \eqref{eq:44} on the entire interval \([0,1)\).
Finally, since \(Q_n^\alpha nL^*(n)\to1/\alpha\), the uniform convergence in \eqref{eq:44} is equivalent to that in \eqref{eq:45}.
In the finite-variance case, \(\alpha=1\) and \(C=B/2\), so \eqref{eq:48} recovers the classical Basic Lemma \eqref{eq:1}.

\subsection*{Remark 4}\label{remark-4}

If \(L(x)\equiv C\), \(0<C\le(1+\alpha)^{-1}\), then \(\rho_n(s)=1\),
\(l(n,s)=0\), \(M(n)=C\log n\) and one can take \(\tau_n=\omega_n=0\).
Theorem 1 yields

\begin{equation}
Q_n=(\alpha Cn)^{-1/\alpha}\left[1-\frac{1+\alpha}{2\alpha^2}\frac{\log n}{n}+o(\log n/n)\right].\tag{50}\label{eq:50}
\end{equation}

By Theorem 2, uniformly on \(S_\delta\),

\begin{equation}
B_n(s)=(1-s)^{-\alpha}+\alpha Cn+\frac{(1+\alpha)C}{2}\log n+o(\log n).\tag{51}\label{eq:51}
\end{equation}

The coarser bound holds uniformly on the full interval \([0,1)\):
indeed, \(0<A_k(s)\le A_k=O((k+1)^{-1})\), and the exact increment is
\(\alpha C+O(A_k(s))\) uniformly in \(s\) (the argument \(CA_k(s)\) is
at most \(C<1\)). Summing gives

\begin{equation}
B_n(s)=(1-s)^{-\alpha}+\alpha Cn+O(\log n).\tag{52}\label{eq:52}
\end{equation}

\begin{equation}
q_n(s)=[(1-s)^{-\alpha}+\alpha Cn]^{-1/\alpha}[1+O(\log n/n)].\tag{53}\label{eq:53}
\end{equation}

\begin{equation}
q_n(s)^\alpha=\frac{1+\beta(n,s)}{(1-s)^{-\alpha}+\alpha Cn},\quad \sup_{s<1}|\beta(n,s)|=O(\log n/n).\tag{54}\label{eq:54}
\end{equation}

This proves \eqref{eq:7} directly; see also \cite{ref8}. The logarithmic coefficient
in \eqref{eq:51} cannot be extended uniformly to \([0,1)\): take
\(s_n=1-n^{-2/\alpha}\). Then \(A_k(s_n)\le n^{-2}\) for all \(k\), and
the total excess over \(\alpha Cn\) in the increments is \(O(n^{-1})\),
rather than a positive multiple of \(\log n\).

\subsection*{Remark 5}\label{remark-5}

Suppose that the following additional condition holds (cf.~\cite{ref17}):

\begin{equation}
\frac{L(xL^{1/\alpha}(x))}{L(x)}\to1,\qquad x\downarrow0.\tag{55}\label{eq:55}
\end{equation}

Slack's relation gives
\(Q_nL^{1/\alpha}(Q_n)\sim(\alpha n)^{-1/\alpha}\). By \eqref{eq:55} and the
uniform convergence theorem for slowly varying functions,

\begin{equation}
L^*(n)\sim\widehat L(n):=L(n^{-1/\alpha}),\tag{56}\label{eq:56}
\end{equation}

\begin{equation}
Q_n\sim[\alpha n\widehat L(n)]^{-1/\alpha}.\tag{57}\label{eq:57}
\end{equation}

However, replacing only the principal term \(nL^*(n)\) by
\(n\widehat L(n)\) in the refined formulas requires, respectively,

\begin{equation}
n[L^*(n)-\widehat L(n)]=o(M(n)),\tag{58}\label{eq:58}
\end{equation}

\begin{equation}
n[L^*(n)-\widehat L(n)]=o(\gamma(n)).\tag{59}\label{eq:59}
\end{equation}

Neither follows from \eqref{eq:55}. In Example 5 the expansion of \(L(x)\) with
\(x=n^{-1/\alpha}\) gives, writing \(w=\log n\),
\(\widehat L(n)=w^{-q}[1-q^2\log w/w+q\log\alpha/w+o(1/w)]\). Thus

\[
L^*(n)-\widehat L(n)\sim\frac{q^2\log\log n}{(\log n)^{q+1}}.
\]

Condition \eqref{eq:55} holds because

\[
\log(1/(xL^{1/\alpha}(x)))=\log(1/x)+O(\log\log(1/x))
\]

and \(L(x)\sim(\alpha\log(1/x))^{-q}\). Nevertheless
\(n[L^*(n)-\widehat L(n)]/M(n)\to\infty\) in the divergent regimes and
the corresponding ratio to \(\gamma(n)\) tends to infinity in the
convergent regime. This illustrates the importance of retaining the
exact \(L^*(n)\) in the refined expansion.

\section{Auxiliary statements}\label{auxiliary-statements}

\subsection*{Lemma 1}\label{lemma-1}

For any offspring generating function and any \(n\) with \(Q_n>0\),

\begin{equation}
1-s\le\frac{q_n(s)}{Q_n}\le1,\qquad 0\le s<1.\tag{60}\label{eq:60}
\end{equation}

In particular the ratio is at least \(\delta\) on \(S_\delta\).
\textbf{Proof.} For any positive integer \(j\), \(1-s\le1-s^j\le1\).
Since \(q_n(s)=\mathbb E[1-s^{Z(n)};Z(n)>0]\), taking expectations gives
the inequalities. The lower bound is sharp, for instance when
\(f(s)=1-p+ps\), \(0<p<1\), since \(Z(n)\) is then Bernoulli.
\(\square\)

\subsection*{Lemma 2}\label{lemma-2}

For any positive slowly varying function with representation \eqref{eq:8}, and
any generating function with \(Q_n>0\), the quantities defined above
satisfy

\begin{equation}
\sup_{s\in S_\delta}|\rho_n(s)-1|\le(\gamma_\delta\tau_n+\omega_n)e^{\gamma_\delta\tau_n}.\tag{61}\label{eq:61}
\end{equation}

\textbf{Proof.} By \eqref{eq:8},

\[
\rho_n(s)=\frac{C(q_n(s))}{C(Q_n)}e^{I_n(s)},\quad I_n(s)=\int_{q_n(s)}^{Q_n}\frac{\varepsilon(t)}t\,dt.
\]

Lemma 1 implies
\(|I_n(s)|\le\tau_n\log(Q_n/q_n(s))\le\gamma_\delta\tau_n\). Since
\(|e^u-1|\le|u|e^{|u|}\),

\[
|\rho_n(s)-1|\le|e^{I_n(s)}-1|+\left|\frac{C(q_n(s))}{C(Q_n)}-1\right|e^{|I_n(s)|}.
\]

Taking the supremum proves \eqref{eq:61}. \(\square\)

\subsection*{Lemma 3}\label{lemma-3}

If \(Q_n>0\) and \(Q_n\to0\), then \(\tau_n\to0\), \(\omega_n\to0\) and
\(\rho_n(s)\to1\) uniformly on \(S_\delta\). These assumptions on
\(Q_n\) hold for a nontrivial process with \(0<f'(1)\le1\),
\(f(s)\ne s\).

\textbf{Proof.} For the indicated process, \(f(s)>s\) on \([0,1)\) by
convexity (strict convexity if the offspring law has mass at a point
\(j\ge2\); the nonidentity linear case is immediate). Also \(f(s)<1\)
for \(s<1\), since the mean is positive. Thus \(f_n(0)\uparrow1\), by
continuity and absence of a smaller fixed point, and \(Q_n>0\). The
limit of \(\varepsilon\) gives \(\tau_n\to0\). Let
\(\Delta_n=\sup_{0<t\le Q_n}|C(t)-C|\to0\). For large \(n\),
\(C-\Delta_n>0\) and, since \(0<q_n(s)\le Q_n\),

\[
\sup_{s<1}\left|\frac{C(q_n(s))}{C(Q_n)}-1\right|\le\frac{2\Delta_n}{C-\Delta_n}\to0.
\]

In particular \(\omega_n\to0\); Lemma 2 completes the proof. \(\square\)

\subsection*{Lemma 4}\label{lemma-4}

Let \(a_k(s)\) and \(a(s)\) be bounded real functions on a set \(S\),
and \(b_k>0\). Suppose \(\sup_{s\in S}|a_k(s)/b_k-a(s)|\to0\). (i) If
\(\sum b_k=\infty\), then uniformly on \(S\),

\begin{equation}
\sum_{k=1}^{n}a_k(s)=a(s)\sum_{k=1}^{n}b_k+o\left(\sum_{k=1}^{n}b_k\right).\tag{62}\label{eq:62}
\end{equation}

\begin{enumerate}
\def\labelenumi{(\roman{enumi})}
\setcounter{enumi}{1}
\tightlist
\item
  If \(\sum b_k<\infty\), the series \(\sum a_k(s)\) converges
  absolutely and uniformly and
\end{enumerate}

\begin{equation}
\sum_{k=n}^\infty a_k(s)=a(s)\sum_{k=n}^\infty b_k+o\left(\sum_{k=n}^\infty b_k\right).\tag{63}\label{eq:63}
\end{equation}

\textbf{Proof.} Given \(\eta>0\), there is \(K\) such that
\(|a_k(s)-a(s)b_k|\le\eta b_k\) for \(k\ge K\), uniformly in \(s\). In
(i), the sum of the finitely many initial differences is bounded and
negligible relative to \(\sum_{k\le n}b_k\), and the remaining sum is
bounded by \(\eta\sum b_k\). In (ii), \(|a_k(s)|\le(\sup_S|a|+1)b_k\)
for large \(k\), so the Weierstrass test applies. For \(n\ge K\), the
absolute tail difference is bounded by \(\eta\sum_{k\ge n}b_k\). Since
\(\eta\) is arbitrary, both assertions follow. \(\square\)

The divergence requirement in (i) is essential: if \(a_k=k^{-3}\) and
\(b_k=k^{-2}\), then \(a_k/b_k\to0\) but the ratio of the partial sums
tends to \(\zeta(3)/\zeta(2)>0\). In contrast, the tail of \(a_k\) is
asymptotic to \(1/(2n^2)\) and the tail of \(b_k\) to \(1/n\).

\subsection*{Lemma 5}\label{lemma-5}

Under \eqref{eq:6}, if \(a_n\to a>0\) and \(b_n\to b>0\), then

\begin{equation}
\frac{Q_{\lfloor na_n\rfloor}}{Q_{\lfloor nb_n\rfloor}}\to(b/a)^{1/\alpha}.\tag{64}\label{eq:64}
\end{equation}

The corresponding convergence of
\(Q_{\lfloor nu\rfloor}/Q_{\lfloor nv\rfloor}\) to \((v/u)^{1/\alpha}\)
is uniform for \(u,v\) in any compact subinterval of \((0,\infty)\).

\textbf{Proof.} We put
\[\varphi(x)=x^\alpha L(x)=[f(1-x)-1+x]/x.\] The numerator
is convex and vanishes at zero; thus \(\varphi\) is nondecreasing. Also \(\varphi\)
is regularly varying with index \(\alpha>0\). By Slack \cite{ref6},

\[
\frac{\varphi(Q_{\lfloor na_n\rfloor})}{\varphi(Q_{\lfloor nb_n\rfloor})}\to b/a.
\]

Write \(r=(b/a)^{1/\alpha}\). For \(0<c_1<r<c_2\), regular variation
yields

\[
\varphi(c_i Q_{\lfloor nb_n\rfloor})/\varphi(Q_{\lfloor nb_n\rfloor})\to c_i^\alpha,\quad i=1,2.
\]

By monotonicity, for sufficiently large \(n\),

\[
c_1Q_{\lfloor nb_n\rfloor}<Q_{\lfloor na_n\rfloor}<c_2Q_{\lfloor nb_n\rfloor}
\]

Let \(c_1\uparrow r\) and \(c_2\downarrow r\). This proves \eqref{eq:64}. If
uniform convergence failed on a compact rectangle, one could choose
violating sequences \(u_n,v_n\) and pass to a subsequence on which both
converge to positive limits; \eqref{eq:64} would contradict the violation.
\(\square\)

\subsection*{Lemma 6}\label{lemma-6}

Under \eqref{eq:6}, \(L^*(x)=L(Q_{\lfloor x\rfloor})\) is slowly varying at
infinity. Moreover, the following assertions hold.

(i) As \(n\to\infty\),

\begin{equation}
\sum_{k=0}^{n-1}L^*(k)=nL^*(n)+l(n)\sim nL^*(n)\to\infty,\quad l(n)=o(nL^*(n)),\tag{65}\label{eq:65}
\end{equation}

\begin{equation}
M(n)=o(nL^*(n)).\tag{66}\label{eq:66}
\end{equation}

\begin{enumerate}
\def\labelenumi{(\roman{enumi})}
\setcounter{enumi}{1}
\tightlist
\item
  The series \(\sum_{k\ge1}L^*(k)/k\) and integral \(M(\infty)\)
  converge or diverge together. In the divergent case, \(M\) is slowly
  varying at infinity and
\end{enumerate}

\begin{equation}
\sum_{k=1}^{n-1}L^*(k)/k\sim M(n),\quad L^*(n)=o(M(n)).\tag{67}\label{eq:67}
\end{equation}

In the convergent case, \(\gamma\) is slowly varying at infinity,
\(\gamma(n)\to0\), and

\begin{equation}
\sum_{k=n}^\infty L^*(k)/k\sim\gamma(n),\quad L^*(n)=o(\gamma(n)).\tag{68}\label{eq:68}
\end{equation}

\begin{enumerate}
\def\labelenumi{(\roman{enumi})}
\setcounter{enumi}{2}
\tightlist
\item
  For any \(p>1\),
\end{enumerate}

\begin{equation}
\sum_{k=n}^\infty\frac{L^*(k)}{k^p}\sim\frac{L^*(n)}{(p-1)n^{p-1}}.\tag{69}\label{eq:69}
\end{equation}

\textbf{Proof.} For \(\lambda>0\) and \(n=\lfloor x\rfloor\), Lemma 5
gives \(Q_{\lfloor\lambda x\rfloor}/Q_n\to\lambda^{-1/\alpha}\). The
uniform convergence theorem \cite{ref10} for slowly varying functions
implies \(L^*(\lambda x)/L^*(x)\to1\). By Karamata's integral theorem
\cite{ref10},

\[
\int_1^n L^*(t)\,dt=\sum_{k=1}^{n-1}L^*(k)\sim nL^*(n)\to\infty.
\]

The definition of \(l(n)\) proves \eqref{eq:65}. To prove \eqref{eq:66}, for any
\(\eta>0\) choose \(a>1\) with \(1/a<\eta\). Then
\(M(n)\le M(a)+\eta\int_a^n L^*(t)dt\); divide by \(nL^*(n)\) and let
\(\eta\downarrow0\).

For (ii), the step-function definition gives exactly

\[
M(n)=\sum_{k=1}^{n-1}L^*(k)\log(1+1/k),\quad \gamma(n)=\sum_{k=n}^\infty L^*(k)\log(1+1/k)
\]

when the second sum is finite. Since \(\log(1+1/k)\sim1/k\), equivalence
of convergence and the two sum asymptotics follow by comparison and
Lemma 4. For fixed \(\lambda>1\), uniform convergence gives
\(\int_{x/\lambda}^x L^*(t)dt/t\sim L^*(x)\log\lambda\) and
\(\int_x^{\lambda x}L^*(t)dt/t\sim L^*(x)\log\lambda\). These integrals
are bounded by \(M(x)\) and \(\gamma(x)\), respectively, in their
respective regimes. Letting \(\lambda\) be arbitrarily large shows
\(L^*(x)=o(M(x))\) or \(o(\gamma(x))\). The slow variation of \(M\) is
known from Parameswaran \cite{ref11}; for completeness, the first integral
estimate and its analogue on \([x,\lambda x]\) show
\(M(\lambda x)-M(x)=O(L^*(x))=o(M(x))\) for fixed \(\lambda>0\). The
corresponding identity for \(\gamma\) proves its slow variation. This
proves \eqref{eq:67} and \eqref{eq:68}. The convergence of the integral also implies
\(\gamma(x)\to0\) and consequently \(L^*(x)\to0\).

For (iii), Karamata's theorem gives
\(\int_n^\infty L^*(t)t^{-p}dt\sim L^*(n)n^{1-p}/(p-1)\). The
step-function definition and \(k\le t<k+1\) yield

\[
\left(\frac n{n+1}\right)^p\sum_{k=n}^\infty\frac{L^*(k)}{k^p}\le\int_n^\infty\frac{L^*(t)}{t^p}dt\le\sum_{k=n}^\infty\frac{L^*(k)}{k^p}.
\]

This proves \eqref{eq:69}. \(\square\)

\subsection*{Lemma 7}\label{lemma-7}

Under \eqref{eq:6}, for each fixed \(\delta\in(0,1)\),

\begin{equation}
\sup_{s\in S_\delta}|q_n(s)/Q_n-1|=O(n^{-1}),\tag{70}\label{eq:70}
\end{equation}

\begin{equation}
\sup_{s\in S_\delta}|f_n(s)-f_n(0)|=O(Q_n/n),\tag{71}\label{eq:71}
\end{equation}

\begin{equation}
\sup_{s\in S_\delta}|B_n(s)-B_n(0)|=O(L^*(n)).\tag{72}\label{eq:72}
\end{equation}

\textbf{Proof.} By Lemma 3 there exists a positive integer
\(m=m(\delta)\) with \(f_m(0)\ge1-\delta\). By monotonicity and the
composition property, \(f_n(0)\le f_n(s)\le f_n(f_m(0))=f_{n+m}(0)\) on
\(S_\delta\). Hence \(Q_{n+m}\le q_n(s)\le Q_n\). On the other hand, \eqref{eq:6}
gives \(Q_{n+1}/Q_n=1-Q_n^\alpha L^*(n)\). Slack's asymptotic relation
\cite{ref6} implies \(Q_{n+1}/Q_n=1-1/(\alpha n)+o(n^{-1})\). As \(m\) is
fixed,

\begin{equation}
\frac{Q_{n+m}}{Q_n}=\prod_{j=0}^{m-1}\frac{Q_{n+j+1}}{Q_{n+j}}=1-\frac m{\alpha n}+o(n^{-1}).\tag{73}\label{eq:73}
\end{equation}

The squeeze inequality proves \eqref{eq:70}; \eqref{eq:71} follows from
\(f_n(s)-f_n(0)=Q_n[1-q_n(s)/Q_n]\). Moreover, Taylor's formula, \eqref{eq:70}
and Slack's relation yield

\[
B_n(s)-B_n(0)=Q_n^{-\alpha}[(q_n(s)/Q_n)^{-\alpha}-1]=O(Q_n^{-\alpha}/n)=O(L^*(n)).
\]

This proves \eqref{eq:72}. \(\square\)

\textbf{Sharpness.} For fixed \(m\ge1\)
and \(s_m=f_m(0)\), \(q_n(s_m)=Q_{n+m}\); hence \eqref{eq:73} gives

\[
\begin{aligned}n[1-q_n(s_m)/Q_n]&\to m/\alpha,\\ n[f_n(s_m)-f_n(0)]/Q_n&\to m/\alpha,\\ [B_n(s_m)-B_n(0)]/L^*(n)&\to m\alpha.\end{aligned}
\]

Thus the orders cannot in general be improved on compact intervals
containing \(s_m\). Related stronger pointwise results occur in the
theory of invariant measures (see \cite{ref6,ref28}); we use the elementary
composition argument for the uniform bounds.

\subsection*{Lemma 8}\label{lemma-8}

Under \eqref{eq:6}, \(L\) is differentiable on \((0,1)\) and

\begin{equation}
\lim_{x\downarrow0}\frac{xL'(x)}{L(x)}=0.\tag{74}\label{eq:74}
\end{equation}

Moreover, for any fixed \(\delta\in(0,1)\),

\begin{equation}
\sup_{s\in S_\delta}|\rho_n(s)-1|=o(n^{-1}).\tag{75}\label{eq:75}
\end{equation}

\textbf{Proof.} The logarithmic derivative property used below is a
classical consequence of regular variation with the appropriate
monotonicity hypothesis (see \cite{ref10} and its application to critical
branching processes in \cite{ref27}). For completeness, we give a direct
proof.

We put
\[F(x)=f(1-x)-1+x=x^{1+\alpha}L(x).\]
Analyticity of \(f\) on
the open unit disk gives differentiability of \(L\) on \((0,1)\). The
function \(F\) is regularly varying at zero with index \(1+\alpha\);
moreover, \(F^{(2)}(x)=f^{(2)}(1-x)\ge0\). For fixed \(\lambda>1\),
convexity gives

\[
\frac{F(x)-F(x/\lambda)}{x(1-1/\lambda)}\le F'(x)\le\frac{F(\lambda x)-F(x)}{x(\lambda-1)}.
\]

Divide by \(F(x)/x>0\) and take the lower and upper limits as
\(x\downarrow0\). Regular variation yields

\[
\begin{aligned}\frac{1-\lambda^{-(1+\alpha)}}{1-\lambda^{-1}}&\le\liminf_{x\downarrow0}\frac{xF'(x)}{F(x)}\\ &\le\limsup_{x\downarrow0}\frac{xF'(x)}{F(x)}\le\frac{\lambda^{1+\alpha}-1}{\lambda-1}.\end{aligned}
\]

Letting \(\lambda\downarrow1\) gives \(xF'(x)/F(x)\to1+\alpha\). But
\(xF'(x)/F(x)=1+\alpha+xL'(x)/L(x)\), proving \eqref{eq:74}. Put
\(\eta_n=\sup_{0<x\le Q_n}|xL'(x)/L(x)|\). By \eqref{eq:74} and Lemma 3,
\(\eta_n\to0\). By Lemma 7, \(\log(Q_n/q_n(s))=O(n^{-1})\) uniformly on
\(S_\delta\). Therefore

\[
|\log\rho_n(s)|=\left|\int_{q_n(s)}^{Q_n}\frac{L'(t)}{L(t)}dt\right|\le\eta_n\log\frac{Q_n}{q_n(s)}=O(\eta_n/n).
\]

Applying \(|e^u-1|\le|u|e^{|u|}\) gives \eqref{eq:75}. \(\square\)

\textbf{Remark.} For the specific \(L\) from \eqref{eq:6}, \eqref{eq:74} permits the
normalized representation

\[
L(x)=L(1)\exp\left\{\int_x^1\frac{\varepsilon_L(t)}t\,dt\right\},\quad \varepsilon_L(t)=-tL'(t)/L(t)\to0.
\]

Here \(L(1)=f(0)>0\) and \(\varepsilon_L\) is bounded (also near 1 by
analyticity of \(f\) near zero). Thus in \eqref{eq:8} one can choose
\(C(x)\equiv L(1)\), giving \(\omega_n=0\), \(\tau_n=\eta_n\). In this
representation \eqref{eq:75} also follows directly from Lemma 2 with its sharper
bound \(|I_n(s)|\le\tau_n\log(Q_n/q_n(s))\), together with Lemmas 3 and
7.

\section{Proofs of the main
results}\label{proofs-of-the-main-results}

\subsection*{Proof of Theorem 1}\label{proof-of-theorem-1}

Substituting \(s=f_n(0)\) into \eqref{eq:6} yields \(Q_{n+1}=Q_n[1-A_nL^*(n)]\).
Thus, with \(u_n=A_nL^*(n)\),

\begin{equation}
B_{n+1}=B_n(1-u_n)^{-\alpha},\quad u_n\sim1/(\alpha n).\tag{76}\label{eq:76}
\end{equation}

We have \(0<u_n<1\) for every \(n\), and \(u_n\to0\). Taylor's expansion
\((1-u)^{-\alpha}=1+\alpha u+c_2u^2+c_3u^3+O(u^4)\) gives

\begin{equation}
\begin{aligned}B_{n+1}-B_n={}&\alpha L^*(n)+c_2A_n[L^*(n)]^2+c_3A_n^2[L^*(n)]^3\\ &+O(A_n^3[L^*(n)]^4).\end{aligned}\tag{77}\label{eq:77}
\end{equation}

Put \(r_n=B_{n+1}-B_n-\alpha L^*(n)\). By \eqref{eq:76},
\(A_n[L^*(n)]^2\sim L^*(n)/(\alpha n)\) and
\(A_n^2[L^*(n)]^3\sim L^*(n)/(\alpha^2 n^2)\). Therefore

\begin{equation}
r_n\sim\frac{1+\alpha}{2}\frac{L^*(n)}n.\tag{78}\label{eq:78}
\end{equation}

Also \(r_n=B_n[(1-u_n)^{-\alpha}-1-\alpha u_n]>0\), since the function
\((1-u)^{-\alpha}\) is strictly convex on \([0,1)\). Summing the exact
identity \(B_{k+1}-B_k=\alpha L^*(k)+r_k\) from \(k=0\) to \(n-1\),
using \(B_0=1\) and the definition of \(l(n)\), gives

\begin{equation}
B_n=1+\alpha nL^*(n)+\alpha l(n)+\sum_{k=0}^{n-1}r_k.\tag{79}\label{eq:79}
\end{equation}

\textbf{(i) Divergent case.} By Lemma 6(ii), the series
\(\sum_{k\ge1}L^*(k)/k\) diverges and its partial sums up to \(n-1\) are
asymptotic to \(M(n)\). By Lemma 4(i) and \eqref{eq:78},

\begin{equation}
\sum_{k=0}^{n-1}r_k=\frac{1+\alpha}{2}M(n)+o(M(n)).\tag{80}\label{eq:80}
\end{equation}

The finite initial term is absorbed into the error since
\(M(n)\to\infty\). Substitution into \eqref{eq:79} proves \eqref{eq:9}. By Lemma 6(i),
\(l(n)=o(nL^*(n))\), \(M(n)=o(nL^*(n))\). Put
\(K_n=\alpha l(n)+(1+\alpha)M(n)/2\). Then

\[
Q_n=[\alpha nL^*(n)]^{-1/\alpha}\left[1+\frac{K_n+o(M(n))}{\alpha nL^*(n)}\right]^{-1/\alpha}.
\]

Taylor's formula \((1+x)^{-1/\alpha}=1-x/\alpha+O(x^2)\) proves \eqref{eq:10}:
the quadratic error is
\(O(((|l(n)|+M(n))/(nL^*(n)))^2)=o((|l(n)|+M(n))/(nL^*(n)))\).
Alternatively, \(T_n\sim\alpha nL^*(n)\) and \(B_n=T_n+o(M(n))\) give
the sharper relative error in the inverse-power representation, without
linearizing \(l(n)\) and \(M(n)\).

\textbf{(ii) Convergent case.} By Lemma 6(ii),
\(\sum_{k\ge1}L^*(k)/k<\infty\). Then \eqref{eq:78} and Lemma 4(ii) imply
convergence of \(\sum_{k\ge0}r_k\). Define
\(\Lambda=1+\sum_{k\ge0}r_k>1\). This gives \eqref{eq:13}. Also, applying Lemma
4(ii) and Lemma 6(ii), we obtain

\begin{equation}
\sum_{k=n}^{\infty}r_k=\frac{1+\alpha}{2}\sum_{k=n}^\infty\frac{L^*(k)}k+o\left(\sum_{k=n}^\infty\frac{L^*(k)}k\right)=\frac{1+\alpha}{2}\gamma(n)+o(\gamma(n)).\tag{81}\label{eq:81}
\end{equation}

Substituting \(1+\sum_{k<n}r_k=\Lambda-\sum_{k\ge n}r_k\) into \eqref{eq:79}
proves \eqref{eq:11}. Since \(l(n)=o(nL^*(n))\), \(nL^*(n)\to\infty\) by Lemma
6(i), and \(\gamma(n)\to0\), the correction
\(\alpha l(n)+\Lambda-(1+\alpha)\gamma(n)/2\) is \(o(nL^*(n))\).
Taylor's formula for the inverse power now gives \eqref{eq:12}, with quadratic
error \(o((|l(n)|+1)/(nL^*(n)))\). Finally \(J_n\sim\alpha nL^*(n)\) and
\(B_n=J_n+o(\gamma(n))\) give the stated sharper inverse-power
representation. \(\square\)

\subsection*{Proof of Theorem 2}\label{proof-of-theorem-2}

Fix \(\delta\in(0,1)\). All asymptotics below are uniform for
\(s\in S_\delta\) unless stated otherwise. Substitution of \(f_k(s)\)
into \eqref{eq:6} gives \(q_{k+1}(s)=q_k(s)[1-A_k(s)L_k(s)]\) and hence

\begin{equation}
B_{k+1}(s)=B_k(s)[1-A_k(s)L_k(s)]^{-\alpha}.\tag{82}\label{eq:82}
\end{equation}

Put \(u_k(s)=A_k(s)L_k(s)\in(0,1)\). By Lemmas 1--3, \(\rho_k(s)\to1\)
uniformly; since \(A_k(s)\le A_k\), we have
\(u_k(s)\le A_kL^*(k)\rho_k(s)=O(k^{-1})\) by Slack \cite{ref6}. Thus for
all sufficiently large \(k\), independently of \(s\), \(u_k(s)\le1/2\).
Taylor's formula on this interval has a uniformly bounded fourth-order
remainder and gives

\begin{equation}
\begin{aligned}B_{k+1}(s)-B_k(s)={}&\alpha L_k(s)+c_2A_k(s)L_k^2(s)\\ &+c_3A_k^2(s)L_k^3(s)+O(A_k^3(s)L_k^4(s)).\end{aligned}\tag{83}\label{eq:83}
\end{equation}

\textbf{(i) General representation.} For any fixed \(r>1\),

\begin{equation}
\begin{aligned}A_k^r(s)L_k^{r+1}(s)&\le\rho_k^{r+1}(s)A_k^r[L^*(k)]^{r+1}\\ &=O(L^*(k)/k^r).\end{aligned}\tag{84}\label{eq:84}
\end{equation}

The last estimate follows from uniform boundedness of \(\rho_k\) and
\(A_kL^*(k)\sim1/(\alpha k)\). Lemma 6(iii) gives convergence of
\(\sum_{k\ge1}L^*(k)/k^r\). The Weierstrass test proves uniform
convergence of \(\sum A_k^r(s)L_k^{r+1}(s)\), in particular of \(N(s)\)
(\(r=2\)). By \eqref{eq:83},

\begin{equation}
d_k(s)=c_3A_k^2(s)L_k^3(s)+O(A_k^3(s)L_k^4(s)).\tag{85}\label{eq:85}
\end{equation}

By \eqref{eq:84}, \(d_k(s)=O(L^*(k)/k^2)\) uniformly, so \(\mathcal D(s)\)
converges absolutely and uniformly. All individual summands are
continuous because \(L\) is continuous at positive arguments up to 1 and
\(q_k(s)>0\). Hence \(N\) and \(\mathcal D\) are continuous on \([0,1)\)
by local uniform convergence. Furthermore, Lemmas 7 and 8 give
\(q_k(s)/Q_k=1+O(k^{-1})\) and \(\rho_k(s)=1+o(k^{-1})\). Thus

\begin{equation}
A_k(s)L_k(s)=A_kL^*(k)(q_k(s)/Q_k)^\alpha\rho_k(s)\sim\frac1{\alpha k}.\tag{86}\label{eq:86}
\end{equation}

Consequently \(A_k^2(s)L_k^3(s)\sim L^*(k)/(\alpha^2 k^2)\) and
\(A_k^3(s)L_k^4(s)=O(L^*(k)/k^3)\). By \eqref{eq:85},

\begin{equation}
d_k(s)=\frac{c_3}{\alpha^2}\frac{L^*(k)}{k^2}+o(L^*(k)/k^2).\tag{87}\label{eq:87}
\end{equation}

Applying Lemma 4(ii) and Lemma 6(iii) to \eqref{eq:87} gives

\begin{equation}
\sum_{k=n}^\infty d_k(s)=\frac{c_3}{\alpha^2}\frac{L^*(n)}n+o(L^*(n)/n).\tag{88}\label{eq:88}
\end{equation}

Sum the defining identity for \(d_k(s)\) over \(k=0,\ldots,n-1\), using
\(B_0(s)=(1-s)^{-\alpha}\):

\begin{equation}
B_n(s)=(1-s)^{-\alpha}+\alpha\sum_{k=0}^{n-1}L_k(s)+c_2\Phi_n(s)+\sum_{k=0}^{n-1}d_k(s).\tag{89}\label{eq:89}
\end{equation}

The exact identity
\(\sum_{k<n}L_k(s)=nL_n(s)+l(n,s)=nL^*(n)\rho_n(s)+l(n,s)\) and the tail
formula \eqref{eq:88} prove \eqref{eq:26}. Relation \eqref{eq:27} is Lemma 8. Moreover, \eqref{eq:85} and
\eqref{eq:84} bound the terms of the series for \(\mathcal R\) by
\(O(L^*(k)/k^3)\) uniformly. The series converges absolutely and
uniformly and defines a continuous function. Termwise addition proves
\eqref{eq:35}. The positivity of the coefficients in the binomial expansion for
\((1-u)^{-\alpha}\) gives \(d_k(s)>c_3A_k^2(s)L_k^3(s)\) for all \(k\)
and \(s<1\), so \(\mathcal R(s)>0\).

\textbf{(ii) Divergent case.} Suppose \(M(\infty)=\infty\). From \eqref{eq:86}
and \(L_k(s)/L^*(k)\to1\) we have

\begin{equation}
A_k(s)L_k^2(s)\sim\frac{L^*(k)}{\alpha k}.\tag{90}\label{eq:90}
\end{equation}

By Lemma 4(i) and Lemma 6(ii), \(\Phi_n(s)=M(n)/\alpha+o(M(n))\),
proving \eqref{eq:29}. For \(l(n,s)\), its definition gives the exact relation

\begin{equation}
\begin{aligned}l(n,s)-l(n)={}&\sum_{k=0}^{n-1}[\rho_k(s)-1]L^*(k)\\ &-n[\rho_n(s)-1]L^*(n).\end{aligned}\tag{91}\label{eq:91}
\end{equation}

By Lemma 8, \([\rho_k(s)-1]L^*(k)=o(L^*(k)/k)\). Applying Lemma 4(i) and
Lemma 6(ii), the partial sum in \eqref{eq:91} is \(o(M(n))\). The last term is
\(o(L^*(n))=o(M(n))\) by Lemma 6(ii). This proves \eqref{eq:28}. Substituting
\eqref{eq:27}--\eqref{eq:29} into \eqref{eq:26} and using \(M(n)\to\infty\), \(L^*(n)=o(M(n))\),
and boundedness of \((1-s)^{-\alpha}\) and \(\mathcal D(s)\) on
\(S_\delta\), we obtain \eqref{eq:30}.

\textbf{(iii) Convergent case.} Suppose \(M(\infty)<\infty\). Lemma
6(ii) gives convergence of \(\sum_{k\ge1}L^*(k)/k\). Applying Lemma
4(ii) to \eqref{eq:90} proves absolute uniform convergence of \(\Phi(s)\) and

\[
\Phi(s)-\Phi_n(s)=\alpha^{-1}\sum_{k=n}^\infty L^*(k)/k+o\left(\sum_{k=n}^\infty L^*(k)/k\right)=\alpha^{-1}\gamma(n)+o(\gamma(n)).
\]

This proves \eqref{eq:32}. Similarly, Lemma 8 and Lemma 4(ii) imply absolute
uniform convergence of \(\mathcal C(s)\) and

\[
\sum_{k=n}^\infty[\rho_k(s)-1]L^*(k)=o(\gamma(n)).
\]

By Lemmas 6(ii) and 8, \(n[\rho_n(s)-1]L^*(n)=o(L^*(n))=o(\gamma(n))\).
Therefore \eqref{eq:91} implies \eqref{eq:31}. Both \(\Phi\) and \(\mathcal C\) are
continuous by local uniform convergence. Substituting \eqref{eq:31} and \eqref{eq:32} into
\eqref{eq:26}, using \(L^*(n)/n=o(\gamma(n))\) and
\(n[\rho_n(s)-1]L^*(n)=o(\gamma(n))\), gives

\begin{equation}
B_n(s)=\alpha nL^*(n)+\alpha l(n)+\Lambda(s)-\frac{1+\alpha}{2}\gamma(n)+o(\gamma(n)),\tag{92}\label{eq:92}
\end{equation}

\begin{equation}
\Lambda(s)=(1-s)^{-\alpha}+\alpha\mathcal C(s)+c_2\Phi(s)+\mathcal D(s).\tag{93}\label{eq:93}
\end{equation}

By Lemma 7 and Lemma 6(ii), \(B_n(s)-B_n(0)=O(L^*(n))=o(\gamma(n))\).
Since \(\gamma(n)\to0\), comparing \eqref{eq:92} at \(s\) and at 0 gives
\(\Lambda(s)=\Lambda(0)\) on \(S_\delta\). As \(\delta\) is arbitrary,
this holds for all \(s<1\). Since \(\mathcal C(0)=0\), the definition of
\(d_k(0)\) yields

\[
\begin{aligned}\Lambda(0)&=1+c_2\Phi(0)+\mathcal D(0)\\ &=1+\sum_{k=0}^\infty[c_2A_k[L^*(k)]^2+d_k(0)]\\ &=1+\sum_{k=0}^\infty[B_{k+1}-B_k-\alpha L^*(k)]=\Lambda.\end{aligned}
\]

This is the constant of Theorem 1. Equations \eqref{eq:92} and \eqref{eq:93} give \eqref{eq:33} and
\eqref{eq:34}, completing the proof. \(\square\)

\subsection*{Proof of Corollary 1}\label{proof-of-corollary-1}

By Theorem 2(i) we have \eqref{eq:38}. Lemma 8 gives
\(nL^*(n)[\rho_n(s)-1]=o(L^*(n))\). By Theorem 2(ii),(iii),
\(l(n,s)=l(n)+O(M(n)+1)\) and \(\Phi_n(s)=O(M(n)+1)\) in both cases; the
continuous function \(\mathcal D\) is bounded on \(S_\delta\). Lemma
6(ii) gives \(L^*(n)=o(M(n))\) or \(o(\gamma(n))\) in the respective
cases. Thus

\begin{equation}
\sup_{s\in S_\delta}|R_n(s)|=O(|l(n)|+M(n)+1).\tag{94}\label{eq:94}
\end{equation}

Since \(H_n(s)\ge\alpha nL^*(n)\), \eqref{eq:39} follows from \eqref{eq:94} and Lemma
6(i). The exact identity \(q_n(s)=[H_n(s)+R_n(s)]^{-1/\alpha}\) proves
\eqref{eq:36} and \eqref{eq:37}. The Taylor expansion of \((1+x)^{-1/\alpha}\) at zero has
coefficients \(1,-1/\alpha,(1+\alpha)/(2\alpha^2)\) and remainder
\(O(|x|^3)\) uniformly for \(|x|\le1/2\). By \eqref{eq:39} this gives \eqref{eq:40} and
\eqref{eq:41}.

In the divergent case, \eqref{eq:30} and
\((1-s)^{-\alpha}\le\delta^{-\alpha}=o(M(n))\) give
\(B_n(s)=H_n(s)+\alpha l(n)+(1+\alpha)M(n)/2+o(M(n))\). By Lemma 6(i),
the expression preceding the error is uniformly asymptotic to
\(\alpha nL^*(n)\). Taking its inverse power and estimating the relative
error proves \eqref{eq:42}. In the convergent case, use \eqref{eq:33} directly: the
expression preceding \(o(\gamma(n))\) is asymptotic to
\(\alpha nL^*(n)\) by Lemma 6(i). The same inverse-power estimate proves
\eqref{eq:43}. In this case the initial term \((1-s)^{-\alpha}\) must not be
added to the constant, since the remainder scale tends to zero.
\(\square\)

\subsection*{Proof of Corollary 2}\label{proof-of-corollary-2}

By definition, \(V_n(s)=\alpha+R_n(s)/(nL^*(n))\). Equations \eqref{eq:94} and
Lemma 6(i) imply \eqref{eq:44}. Multiplication by
\(Q_n^\alpha nL^*(n)\to1/\alpha\) from Slack \cite{ref6} gives \eqref{eq:45}. In the
divergent case, subtract \((1-s)^{-\alpha}=o(M(n))\) uniformly from \eqref{eq:30}
and divide by \(nL^*(n)\) to obtain \eqref{eq:46}. In the convergent case,
subtract \((1-s)^{-\alpha}\) from \eqref{eq:33}, retaining it explicitly, and
divide by \(nL^*(n)\) to obtain \eqref{eq:47}. All these relations are uniform on
\(S_\delta\). \(\square\)

\section*{Declaration of AI Assistance}
The principal mathematical ideas and methods of proof were developed by the author. ChatGPT (OpenAI) was used to refine some asymptotic expansions, construct examples of probability generating functions, and edit the English-language manuscript. The author takes full responsibility for the mathematical content of the paper.

\end{document}